\pdfoutput=1
\documentclass[11pt,a4paper,reqno]{amsart}

\usepackage[margin=1in]{geometry}
\IfFileExists{glyphtounicode.tex}{\input{glyphtounicode}\pdfgentounicode=1}{}
\usepackage{cmap}
\usepackage[T1]{fontenc}
\usepackage[utf8]{inputenc}
\usepackage{lmodern}
\usepackage{microtype}
\usepackage{amsmath,amssymb,amsthm,mathtools,mathrsfs}
\usepackage{xcolor}
\usepackage[hypertexnames=false,colorlinks=true,linkcolor=blue!35!black,
  citecolor=blue!35!black,urlcolor=blue!35!black]{hyperref}
\hypersetup{
  pdftitle={Fixed Splits for Banach-Valued Chaoses},
  pdfauthor={Guangqian Zhao},
  pdfsubject={Version 196: fixed-split comparison and its applications},
  pdfkeywords={weak and strong moments, Banach-valued chaoses, partition estimates, conditional vector means, regular moment growth}
}

\numberwithin{equation}{section}
\allowdisplaybreaks[2]
\theoremstyle{plain}
\newtheorem{theorem}{Theorem}[section]
\newtheorem{corollary}[theorem]{Corollary}
\newtheorem{lemma}[theorem]{Lemma}

\newcommand{\E}{\mathbb E}
\newcommand{\PP}{\mathbb P}

\title[Fixed Splits for Banach-Valued Chaoses]{Fixed Splits for Banach-Valued Chaoses}

\author{Guangqian Zhao}

\address{School of Mathematical Sciences, University of Science and
Technology of China, Hefei 230026, China}
\email{zhaoguangqian@mail.ustc.edu.cn}
\subjclass[2020]{Primary 60E15; Secondary 46B09, 60G15}
\keywords{Banach-valued chaoses, convex order, weak and strong moments, regular moment growth}
\date{}

\begin{document}
\begin{abstract}
We compare Banach-valued multilinear chaoses with scalar tests on fixed
subsets of their inputs. A conditional-mean bridge gives a convex-order
comparison for square-free tensors with a common observation label.
An observation--residual criterion characterizes bridge feasibility.
The split tests determine a scalar comparison law that gives two-sided
bounds in increasing convex order, weak--strong moments, and estimates
at the same tail probability. Independent regular coordinates admit
explicit constants.
For finite-dimensional symmetric laws, a positive self-bridge exists exactly
when all linear projections have uniformly regular moments. A covariance
defect identity gives the sharp maximal self-rate $1/\sqrt{12}$ and
characterizes its Gaussian equality cases. Combining the comparison with
scalar partition estimates gives formulas of every order for Gaussian,
log-concave-tail, and regular-moment coordinates in arbitrary real Banach
spaces. In particular, we prove the Adamczak--Lata{\l}a--Meller Gaussian
chaos conjecture and establish the matching upper bound for Meller's
six-term quadratic lower estimate, extending the latter to regular
moment growth.
\end{abstract}
\maketitle

\section{Introduction}
We compare a Banach-valued multilinear chaos with scalar tests on fixed
subsets of its inputs. Each test direction is independent of the inputs
it tests, while scores from different splits remain coupled. A two-branch
conditional-mean construction, called a bridge, produces this comparison
before a seminorm or a moment exponent is chosen.
Theorem~\ref{thm:residual} characterizes bridge feasibility through an
observation and its conditional residual. Corollary~\ref{cor:comparison-law}
constructs a comparison law solely from the scalar split tests, giving
a two-sided distributional form of the moment comparison.

For one slot, the resulting moment estimate extends the weak--strong
comparison of \cite{LatalaStrzelecka}. For Gaussian slots it proves
\cite[Conjecture~2.2]{ALM}. A proof appeared in an earlier version of
our preprint \cite{ZhaoChaoses}; its resolution is incorporated into
the present paper, where it follows from the fixed-split comparison
without invoking the earlier result.
The quadratic Gaussian question was formulated in
\cite[Conjecture~2]{ALMHW}; see \cite{BMM} for its resolution.
For non-Gaussian inputs, the scalar estimates of
\cite{Latala99,AL12,MellerR,MellerAllOrders} yield partition formulas
of every order under log-concave tails or regular moment growth.
The same comparison supplies the matching upper bound for the six-term
lower estimate of \cite[Proposition~2.1, (8), arXiv~v4]{MellerB}
and extends it to regular moment growth. The scalar inputs and their precise hypotheses are recorded
in Section~\ref{sec:applications}.
All input and tensor spaces are finite-dimensional and real; the output
Banach space is arbitrary.

\section{The fixed-split comparison}\label{sec:split}
Let $[d]=\{1,\ldots,d\}$ and let $X=(X_i)_{i=1}^d$ have independent
centered integrable slots in Hilbert spaces $H_i$. Write
\[
 X_J^\otimes=\bigotimes_{i\in J}X_i,\qquad
 Z_J(X)=\bigotimes_{i\in J}(1,X_i)
       =\bigoplus_{K\subseteq J}X_K^\otimes,\qquad Z=Z_{[d]}.
\]
The empty tensor is $1$, and products of tensors on disjoint slot sets
are always restored to their original slot order. We use convex order
$\preceq_{\rm cx}$ for integrable random vectors and increasing convex
order $\preceq_{\rm icx}$ for integrable real random variables.
Conditional convex order given a label $\xi$ compares the conditional laws
for almost every label.

A \emph{bridge} from a centered law $\nu$ to a centered law $\mu$ on the
same space consists of left and right laws of $(Y,V,U)$, with
$Y\sim\nu$, $U\sim\mu$ in each law and a common $(Y,V)$ marginal.
On the left $U\perp V$; on the right $U\perp Y$. In the mixture with
left weight $1/3$ and right weight $2/3$, require
\begin{equation}\label{eq:slot-bridge}
 \E[U\mid Y,V]=V,\qquad \E[V\mid Y]=rY.
\end{equation}
The number $r>0$ is its rate; a \emph{self-bridge} has $\nu=\mu$.
For independent bridges into the slot laws of $X$, put
\[
 b_J=3^{-d}2^{d-|J|},\qquad r_*=\prod_{i=1}^d r_i,\qquad
 \mathscr R=\bigotimes_{i=1}^d\operatorname{diag}(1,r_iI_{H_i}).
\]

Fix a standard Borel label space with law $\pi$. A \emph{split state}
is a mixture, with pattern weights $b_J$, whose value in pattern $J$ is
\begin{equation}\label{eq:split-state}
 \E[Z_J(X)\mid\Lambda,\xi]\otimes Z_{J^c}(X).
\end{equation}
In each pattern, $\xi\sim\pi$, the selector $\Lambda$ is independent of
$X_J$, and the free slots $X_{J^c}$ are independent of
$(X_J,\Lambda,\xi)$. The joint laws may be chosen separately in the
different patterns.

\begin{theorem}[Fixed-split comparison]\label{thm:split}
Every coupling of the independent source slots $Y$ with $\xi\sim\pi$
admits a split state $B$ and a vector $U\sim X$ such that
\begin{equation}\label{eq:conditional-chain}
 \mathscr R Z(Y)\preceq_{\rm cx\mid\xi}B
                  \preceq_{\rm cx\mid\xi}Z(U).
\end{equation}
Every split state admits the upper comparison.
Consequently, for label-dependent convex tests $f_\xi$, the supremum over
source couplings is at most the supremum over split states, which is at
most the supremum over target couplings. The middle supremum is the sum
of the separately optimized pattern values with weights $b_J$.
These statements apply to finite labels with integrable tests, and to
compact labels with jointly continuous tests of uniform linear growth.
\end{theorem}
\begin{proof}
Take the product of the slot bridges and draw $\xi$ by the prescribed
kernel of $Y$, independently of the additional bridge randomness.
Let $J$ be the set of left slots. The common $(Y_i,V_i)$ marginals make
$J$ independent of $(Y,V,\xi)$, with probability $b_J$.
Tensorizing the regressions gives
\[
 \E[Z(U)\mid Y,V,\xi]=Z(V),\qquad
 \E[Z(V)\mid Y,\xi]=\mathscr R Z(Y).
\]
Write $\E_J$ for expectation in pattern $J$, and put
$S_J=(V_J,Y_{J^c})$ and
$\mathcal H=\sigma(J,V,Y_{J^c},U_{J^c},\xi)$.
Given $S_J$, the tuple $(Y,U_J,\xi)$ is independent of
$(V_{J^c},U_{J^c})$. Moreover, $S_J\perp U_J$, and the free slots
$U_{J^c}$ are independent of $(U_J,S_J,\xi)$. These statements follow
from the left and right independences and the product of the slot kernels.
Hence
\begin{equation}\label{eq:report}
 B:=\E[Z(U)\mid\mathcal H]
   =\E_J[Z_J(U)\mid S_J,\xi]\otimes Z_{J^c}(U)
   \quad\hbox{in pattern }J.
\end{equation}
Thus $B$ is a split state with selector $S_J$.
Since $\sigma(V,\xi)\subseteq\mathcal H$,
$\E[B\mid V,\xi]=Z(V)$. Conditional Jensen, first through $Z(V)$
and then through $B$, gives the lower comparison; \eqref{eq:report}
gives the upper one. For an arbitrary split, Jensen conditional on
$(\Lambda,\xi,X_{J^c})$ proves the same upper comparison. Taking
suprema proves the last assertions, since the patterns may be optimized
separately while retaining their common label marginal $\pi$.
\end{proof}

\subsection{Seminorm readout}
Let $N$ be a seminorm on $\bigotimes_iH_i$, and put
\[
 D=N(X^\otimes),\qquad
 F_J(u)=\E N(u\otimes X_{J^c}^\otimes),\qquad
 C_J=\{z:|\langle z,u\rangle|\leq F_J(u)\ \hbox{for all }u\}.
\]
The bodies $C_J$ are compact and symmetric. Define
$W_{p,J}=\sup_{z\in C_J}\|\langle z,X_J^\otimes\rangle\|_p$ and
$W_{p,\varnothing}=\E D$.

\begin{corollary}[Coupled scalar tests]\label{cor:scores}
If the slot laws have self-bridges of rates $r_i$, there are jointly
coupled scores $Q_J$, with $Q_\varnothing=\E D$, such that
\begin{equation}\label{eq:score-order}
 r_*D\preceq_{\rm icx}\sum_{J\subseteq[d]}b_JQ_J.
\end{equation}
For $J\ne\varnothing$, the score has the law
$\langle\zeta_J,X_J^\otimes\rangle$, where $\zeta_J\in C_J$ is independent
of $X_J$. The scores are not required to be mutually independent.
For every $p\geq1$,
\begin{equation}\label{eq:main-lp}
 \max_J W_{p,J}\leq\|D\|_p
 \leq r_*^{-1}\sum_J b_J\theta_J^{1/p}W_{p,J}.
\end{equation}
Here $\theta_J=1$ in general; for symmetric slot laws one may take
$\theta_\varnothing=1$ and $\theta_J=1/2$ for nonempty $J$.
The same estimates hold for the original slot laws whenever their
common-sign symmetrizations admit self-bridges at the stated rates.
\end{corollary}
\begin{proof}
Choose a measurable active slope $z(V)$ of $N$ at $V^\otimes$ and put
$G=\langle z(V),U^\otimes\rangle$ and
$Q_J=\E_J[G\mid S_J,U_J]$. Such a slope exists in the compact dual
body of $N$; in particular, all these scores are integrable.
The conditional independence in Theorem~\ref{thm:split} gives
\[
 Q_J=\langle\zeta_J(S_J),U_J^\otimes\rangle,
 \qquad \E_J[G\mid Y,S_J,U_J]=Q_J.
\]
For every $u$,
$|\langle\zeta_J(S_J),u\rangle|
 \leq\E_J[N(u\otimes U_{J^c}^\otimes)\mid S_J]=F_J(u)$.
Thus $\zeta_J(S_J)\in C_J$ and is independent of $U_J$.
Conditioning the second displayed identity on $Y$ gives
$\E_J[Q_J\mid Y]=\E_J[G\mid Y]$. Consequently,
\[
 r_*N(Y^\otimes)\leq\E[N(V^\otimes)\mid Y]
             =\sum_J b_J\E_J[Q_J\mid Y].
\]
Couple the finitely many conditional score laws over their common source
$Y$. Increasing conditional Jensen proves \eqref{eq:score-order}, after
replacing $Q_\varnothing\leq\E D$ by its constant upper bound.

Apply this order to $t\mapsto(t_+)^p$ and use Minkowski. For symmetric
slots and nonempty $J$, $Q_J$ is symmetric because $U_J^\otimes$ is
symmetric and independent of its direction. Hence
$\|(Q_J)_+\|_p=2^{-1/p}\|Q_J\|_p\leq2^{-1/p}W_{p,J}$.
The lower bound follows from
$|\langle z,X_J^\otimes\rangle|\leq F_J(X_J^\otimes)$ and conditional
Jensen. Finally, multiplying each entire slot by an independent sign
leaves $D$, every $F_J$, and every scalar absolute moment unchanged.
The signs in the scores can be absorbed into the independent directions;
these directions may also be chosen symmetric in law.
\end{proof}

The same scores also compare convex costs. For every nondecreasing convex
$\Phi:[0,\infty)\to[0,\infty)$ with $\Phi(0)=0$,
\begin{equation}\label{eq:convex-cost}
 \E\Phi(r_*D)\leq b_\varnothing\Phi(\E D)
 +\sum_{J\ne\varnothing}b_J\theta_J
   \sup_{z\in C_J}\E\Phi(|\langle z,X_J^\otimes\rangle|).
\end{equation}
Indeed, replace the scores by their positive parts and apply Jensen,
using $\sum_Jb_J=1$. This includes Young-function costs as well as powers.

\subsection{A comparison law}
\begin{corollary}[Comparison law from split tests]\label{cor:comparison-law}
Under the assumptions of Corollary~\ref{cor:scores}, use its constants
$\theta_J$ and put, for $t\geq0$,
\[
 S_\varnothing(t)=(\E D-t)_+,\qquad
 S_J(t)=\theta_J\sup_{z\in C_J}
 \E\bigl(|\langle z,X_J^\otimes\rangle|-t\bigr)_+,
 \quad J\ne\varnothing.
\]
There is a unique nonnegative integrable law $L_J$ with stop-loss
transform $\E(L_J-t)_+=S_J(t)$. Realize these laws by their decreasing
quantiles on one common uniform parameter, and set $L=\sum_Jb_JL_J$.
Then
\begin{equation}\label{eq:comparison-law}
 L\preceq_{\rm icx}D\preceq_{\rm icx}r_*^{-1}L.
\end{equation}
This law is determined by the scalar test laws and their weights.
Moreover, $L_\varnothing=\E D$, so $L\geq b_\varnothing\E D$ almost surely.
\end{corollary}
\begin{proof}
For $z\in C_J$, $|\langle z,X_J^\otimes\rangle|\leq\E[D\mid X_J]$.
Conditional Jensen gives $S_J(t)\leq\E(D-t)_+$, including the empty
split. Each $S_J$ is convex, nonincreasing, and $1$-Lipschitz, and
tends to zero at infinity. It is therefore the stop-loss transform
of the nonnegative law with survival function $-S'_{J,+}$ and mean
$S_J(0)<\infty$. In particular, $L_J\preceq_{\rm icx}D$.
Jensen and $\sum_Jb_J=1$ give $L\preceq_{\rm icx}D$.

Take the scores from Corollary~\ref{cor:scores} and put $Y_J=(Q_J)_+$.
Their marginal bounds give $Y_J\preceq_{\rm icx}L_J$: when
$\theta_J=1/2$, symmetry yields
$\E(Q_J-t)_+=\tfrac12\E(|Q_J|-t)_+$ for $t\geq0$;
independence of the direction then gives the defining bound $S_J(t)$.
The case $\theta_J=1$ follows by replacing $Q_J$ by $|Q_J|$.
For a nonnegative integrable $T$, let $I_T(v)$ be the integral of its
decreasing quantile over $[0,v]$. Cutting at a quantile, with a
fractional weight at an atom, gives
\[
 I_T(v)=\sup_{0\leq h\leq1,\,\E h=v}\E[hT]
       =\inf_{t\geq0}\{vt+\E(T-t)_+\},\qquad 0\leq v\leq1,
\]
and $\E(T-t)_+=\sup_{0\leq v\leq1}\{I_T(v)-vt\}$ for $t\geq0$.
Consequently,
\[
 I_{\sum_Jb_JY_J}(v)\leq\sum_Jb_JI_{Y_J}(v)
 \leq\sum_Jb_JI_{L_J}(v)=I_L(v).
\]
The equality uses the common quantile parameter; the inverse identity
gives $\sum_Jb_JY_J\preceq_{\rm icx}L$.
Combine this with \eqref{eq:score-order} and $Q_J\leq Y_J$
to obtain the upper comparison.
\end{proof}

\section{Bridge realization and geometry}\label{sec:bridges}
Let $\mathfrak r(\nu,\mu)$ be the supremal feasible rate, now allowing
zero, for centered integrable laws with $\nu\ne\delta_0$.
Write $\beta(\mu)=\mathfrak r(\mu,\mu)$ for the self-rate.
The supremum is attained. Indeed,
$r\E\|Y\|\leq\E\|U\|$ bounds the rates, while
$V\preceq_{\rm cx}U$ gives
\[
 \E[\|V\|\mathbf1_{\{\|V\|>2t\}}]
 \leq2\E(\|V\|-t)_+\leq2\E(\|U\|-t)_+.
\]
The two branch laws are tight with uniformly integrable coordinate norms.
Weak limits preserve the common $(Y,V)$ law and the independences;
bounded continuous tests and truncation preserve both regressions.

\subsection{Observation and residual}
The following criterion describes bridge feasibility using a signal
of independent source and target variables.
\begin{theorem}[Observation--residual criterion]\label{thm:residual}
Let $\nu,\mu$ be centered integrable laws on the same finite-dimensional
real space, and let $r>0$. A bridge from $\nu$ to $\mu$ of rate $r$
exists if and only if there are independent $Y\sim\nu$, $T\sim\mu$
and a standard Borel signal $\xi$, with randomization allowed, such that
\[
 M=\E[T\mid\xi],\qquad \Delta=\E[T\mid Y,\xi]-M
\]
satisfy
\begin{equation}\label{eq:residual}
 \E[M\mid Y]=\tfrac32rY,\qquad
 \mathcal L(-2\Delta\mid\xi)\preceq_{\rm cx}\mu
 \quad\hbox{almost surely}.
\end{equation}
Whenever these conditions hold, the report may be chosen as $V=2M/3$.
\end{theorem}
\begin{proof}
For necessity, take $T=U$ and $\xi=V$ on the right branch.
Write $m_L=\E_L[U\mid Y,V]$ and $m_R=\E_R[U\mid Y,V]$.
The mixture regression is $m_L+2m_R=3V$.
The common $(Y,V)$ law and left independence give
$\E[m_L\mid V]=0$, hence $M=\E[m_R\mid V]=3V/2$.
Thus $m_L=-2\Delta$. Conditional Jensen on the left, where
$\mathcal L(U\mid V)=\mu$, proves the conditional convex order.
The other identity follows from $\E[V\mid Y]=rY$.

Conversely, let $H=h(\xi)$ for a Borel injection $h$ into $[0,1]$.
The conditional order gives
$\mathcal L(H,-2\Delta)\preceq_{\rm cx}\mathcal L(H)\otimes\mu$.
Strassen's theorem \cite{Strassen} supplies a coupling with
\[
 \E[(H',U_L)\mid H,\Delta]=(H,-2\Delta),\qquad
 \mathcal L(H',U_L)=\mathcal L(H)\otimes\mu.
\]
The bounded code coordinates have the same law, and the martingale
identity implies
$\E(H'-H)^2=\E(H')^2-\E H^2=0$.
Thus $H'=H$ almost surely and $U_L\perp\xi$.
Attach the conditional kernel of $U_L$ given $(H,\Delta)$ to the
original $(Y,\xi)$. Since $\Delta$ is measurable with respect to
$(Y,\xi)$, this gives $\E_L[U_L\mid Y,\xi]=-2\Delta$.

Set $V=2M/3$ and take $U_R=T$ on the right. Both branches retain
the same $(Y,\xi)$ law, hence the same $(Y,V)$ marginal.
We have $U_L\perp V$, $U_R\perp Y$, and
\[
 \E[U\mid Y,\xi]
 =\tfrac13(-2\Delta)+\tfrac23(M+\Delta)=V.
\]
Conditioning on $(Y,V)$ proves the first bridge regression;
\eqref{eq:residual} gives $\E[V\mid Y]=rY$.
\end{proof}

\noindent\textit{Closure properties.}
If $aY'\preceq_{\rm cx}Y$ and $bU\preceq_{\rm cx}U'$ with $a,b>0$,
a bridge from $Y$ to $U$ of rate $r$ induces one from $Y'$ to $U'$
of rate $abr$. Attach Strassen kernels independently at $Y$ and $U$
\cite{Strassen}, with
$\E[Y\mid Y']=aY'$ and $\E[U'\mid U]=bU$, and use the report $bV$.
The branch independences and both regressions are preserved.
Linear images preserve rates. Products of bridges with a common rate
preserve that rate, by taking independent products within each branch.
A rate $r$ can be lowered to $tr$, $0\leq t\leq1$, by refreshing the
source with an independent copy with probability $1-t$.

\subsection{Moment doubling and scalar recovery}
\begin{lemma}[Moment doubling]\label{lem:doubling}
For every bridge of rate $r$, seminorm $N$, and $p\geq1$,
\begin{equation}\label{eq:doubling}
 r\|N(Y)\|_{2p}\leq2\|N(U)\|_p.
\end{equation}
In particular, positive self-rates imply all moments and regular moment
growth. For homogeneous tensor seminorms of self-bridged slots the doubling
constant is $2^d/r_*$.
\end{lemma}
\begin{proof}
Put $T=N(U)$, $S=N(V)$, $m=\E T$, and
$t=(rN(Y)-2m/3)_+/2$. Conditional Jensen twice gives
\[
 (rN(Y)-t)_+\leq\E[(S-t)_+\mid Y]
 \leq\E[\mathbf1_{\{S>t\}}(T-t)_+\mid Y].
\]
The right contribution is at most $2m/3$, because $U\perp Y$ there.
On $\{t>0\}$ we have $rN(Y)=2t+2m/3$, so multiplying by $t$ gives
$3t^2\leq\E_L[TS\mid Y]$.
Left independence and $S\preceq_{\rm icx}T$ imply
$\|3t^2\|_p\leq\|T\|_p\|S\|_p\leq\|T\|_p^2$.
Now
$(rN(Y)/2)^2\leq(t+m/3)^2\leq(3t^2+m^2)/2$ proves
\eqref{eq:doubling}. Starting at $p=1$ and iterating gives all moments
for a self-bridge. Iteration over slots, using Minkowski for the mixed
norms, gives the tensor assertion. The same bound holds for absolute
linear tensor tests.
\end{proof}
We next give a canonical erasure construction. Let $X\sim\mu$ be
symmetric, $0<\lambda\leq1$, and let $b$ be an even Borel function,
with $0\leq b\leq1/2$,
such that $(b(x),\lambda xb(x))$ belongs to
\[
 \mathcal K(\mu)=\{(\E\theta,\E[\theta X]):0\leq\theta\leq1\}.
\]
Define $R=AX$ by $\PP(A=1\mid X)=b(X)$.
On the left draw $U,X\sim\mu$ independently and retain with a kernel
$\alpha(x,u)$ satisfying, for $\mu$-almost every $x$,
\begin{equation}\label{eq:retention-kernel}
 \E_U\alpha(x,U)=b(x),\qquad
 \E_U[U\alpha(x,U)]=\lambda xb(x).
\end{equation}
Here is a direct measurable construction. The lift zonoid
$\mathcal K(\mu)$ is compact and convex by weak-* compactness of
$\{0\leq\theta\leq1\}\subset L^\infty(\mu)$.
Partition it into finite Borel cells of diameter at most $1/n$ and replace
$(b(X),\lambda Xb(X))$ on each nonnull cell by its conditional barycentre.
Each barycentre is realized by a function $0\leq\theta_j(U)\leq1$.
Using these finitely many functions on the corresponding cells gives
$0\leq\alpha_n(x,u)\leq1$ whose conditional masses and first moments
converge uniformly off null cells to $(b(x),\lambda xb(x))$.
A weak-* limit in $L^\infty(\mu\otimes\mu)$, tested against
$g(x)(1,u)$ for bounded measurable $g$, proves
\eqref{eq:retention-kernel} because $U$ is integrable.
On the right, with probability $\lambda/2$ set $(U,A)=(X,0)$;
otherwise draw an independent $U\sim\mu$ and retain with probability
$b(X)/(1-\lambda/2)$.
Both branches have the same $(X,A)$ law. On the left $U\perp X$, and
on the right $U\perp R$: both the retained part and the atom $R=0$
have target law $\mu$. In the mixture,
\[
 \E[UA\mid X]=\lambda Xb(X)/3,\qquad
 \E[U\mid X]=\lambda X/3,
 \qquad\E[U\mid X,A]=\lambda X/3.
\]
Symmetry gives $\E[X\mid R]=R$. Thus the new source $R$ and report
$V=\lambda X/3$ form a bridge into $\mu$ of rate $\lambda/3$.
If $X\preceq_{\rm cx}BR$, source transfer gives a self-bridge of rate
$\lambda/(3B)$.

A scalar $G$ is \emph{$K$-regular} if it has all moments and
$\|G\|_{2p}\leq K\|G\|_p$ for $p\geq2$. We take $K\geq1$.
\begin{lemma}[Scalar erasure recovery]\label{lem:scalar}
For a nonzero symmetric $K$-regular scalar $X$, choose $\lambda=1$ and
\[
 b(x)=\tfrac12\PP(|X|\geq|x|),\qquad
 \alpha(x,u)=\tfrac12\mathbf1_{\{|u|\geq|x|\}}(1+x/u),
\]
with zero ratio at $u=0$. Then $X\preceq_{\rm cx}16K^4R$, and
$\beta(\mu)\geq(48K^4)^{-1}$. The power $K^4$ is sharp for this
erasure construction.
\end{lemma}
\begin{proof}
Symmetry verifies \eqref{eq:retention-kernel}. For $T=|X|$,
\begin{equation}\label{eq:erasure-tail}
 \PP(|R|>t)\geq\tfrac14\PP(T>t)^2,\qquad t\geq0.
\end{equation}
Put $m_q=\|X\|_q$, $a=2K^3$, and $B=16K^4$.
It suffices to compare the stop-loss transforms of $T$ and $B|R|$.
For $am_2\leq t<a\|X\|_\infty$, continuity of $q\mapsto m_q$ gives
$q\geq2$ with $t=am_q$. Paley--Zygmund gives
$\PP(T>m_q/2)\geq K^{-2q}/2$. Since $B\geq4a$,
\[
 \E(T-t)_+\leq t(K/a)^{2q}
 \leq\tfrac{t}{4}\PP(T>m_q/2)^2
 \leq\E(B|R|-t)_+.
\]
Above this range the left side vanishes.

For $0\leq t<am_2$, set $Z_0=(T-t/B)_+$, $m=\E Z_0$, and
$v=\E Z_0^2$. Interpolation, together with
$\|Z_0\|_2\geq7m_2/8$ and $\|Z_0\|_4\leq Km_2$, gives
$m^2/v\geq(7/8)^4K^{-4}$.
For an independent copy $Z_0'$, Cauchy--Schwarz gives
\[
 \E\min(Z_0,Z_0')\geq
 \E\frac{Z_0Z_0'}{Z_0+Z_0'}\geq\frac{m^3}{2v},
\]
with zero ratios understood. Integrating \eqref{eq:erasure-tail} yields
$\E(B|R|-t)_+\geq Bm^3/(8v)\geq m\geq\E(T-t)_+$.
Symmetry now gives the convex order and the claimed self-rate.
Finally, if $X$ has masses $\varepsilon/2$ at $\pm1$ and
$1-\varepsilon$ at $0$, then $K=\varepsilon^{-1/4}$ and
$\E|R|=\varepsilon^2/2$. Any recovery $X\preceq_{\rm cx}BR$ for
this erasure requires $B\geq2K^4$. This does not assert optimality
of the fourth power over all possible bridges.
\end{proof}

\subsection{Positive self-rates and Gaussian rigidity}
\begin{theorem}[Self-rate and covariance defect]\label{thm:self}
Let $\mu$ be a nonzero centered integrable law in finite dimension.
If $\mu$ is symmetric, then $\beta(\mu)>0$ exactly when all its linear
projections are $K$-regular for a common $K$. A positive lower bound
depends only on $K$ and the dimension of its support span.
For arbitrary centered $\mu$,
\[
 \beta(\mu)\leq1/\sqrt{12},\qquad
 \beta(\mu)=1/\sqrt{12}\quad\Longleftrightarrow\quad
 \mu\ \hbox{is Gaussian}.
\]
For square-integrable source and target laws, put $Z=rY$, $W=V-Z$,
and $x^{\otimes2}=xx^\top$. Every bridge satisfies
\begin{equation}\label{eq:defect}
 \Sigma_\mu-12r^2\Sigma_\nu
 =\tfrac23\E_L(U-3Z+W)^{\otimes2}
  +\tfrac13\E_R(U-2W)^{\otimes2}.
\end{equation}
Equality of the covariance matrices at a positive rate forces both
marginal laws to be Gaussian. For centered Gaussian $\nu\ne\delta_0$
and $\mu$, including degenerate laws,
\[
 \mathfrak r(\nu,\mu)
 =\max\{r\geq0:12r^2\Sigma_\nu\preceq\Sigma_\mu\},
\]
where $\preceq$ denotes positive-semidefinite order.
\end{theorem}
\begin{proof}
Necessity of regularity follows from Lemma~\ref{lem:doubling}.
For sufficiency work on the $n$-dimensional support span of symmetric
$X\sim\mu$. Use the lift zonoid $\mathcal K=\mathcal K(\mu)$
\cite{KoshevoyMosler} and its sections
$C_s=\{x:(s,sx)\in\mathcal K\}$, $s>0$.
For $\lambda=(2en)^{-1}$ put
$b(x)=\max\{0\leq s\leq1/2:(s,s\lambda x)\in\mathcal K\}$.
Compactness makes $b$ upper semicontinuous, and symmetry makes it even.
By canonical erasure it suffices to show $X\preceq_{\rm cx}BR$ for
some $B=B(n,K)<\infty$.

Let $N_q(u)=\|\langle u,X\rangle\|_q$, and let $\Gamma_q$ have support
function $N_q$. For $q\geq2$ and $u\ne0$, Paley--Zygmund and symmetry give
\[
 \PP(|\langle u,X\rangle|>N_q(u)/2)\geq K^{-2q}/4,
 \qquad C_{e^{-cq}}\supseteq\tfrac12\Gamma_q,
 \quad c=2\log K+\log8.
\]
For the inclusion, retain a mass $e^{-cq}$ from the positive tail in
each direction and compare support functions.
Choose a determinant-maximizing basis $u_1,\ldots,u_n$ of the $N_q$
unit ball. Every point in that ball has basis coefficients of modulus
at most one, since otherwise replacing a column increases the determinant.
Thus Markov gives
\[
 \{X\notin ne\Gamma_q\}\subseteq
 \bigcup_{j=1}^n\{|\langle u_j,X\rangle|>e\},
 \qquad \PP(X\notin ne\Gamma_q)\leq ne^{-q}.
\]
On $\{X\in ne\Gamma_q\}$, the choice of $\lambda$ ensures
$b(X)\geq e^{-cq}$. Choose
\[
 L\geq\max\{1,2\log K+\tfrac12\log(8n)\},\qquad
 H=cL+2\log K+\tfrac12\log8.
\]
Taking $q=Lp$ and subtracting the exceptional probability gives
\begin{equation}\label{eq:retained-projection}
 \PP(|\langle u,R\rangle|>N_p(u)/2)
 \geq e^{-cLp}K^{-2p}/8\geq e^{-Hp},\qquad p\geq2,
\end{equation}
for $u\ne0$.
If $\delta=\PP(|\langle u,X\rangle|>t)>0$, take
$p=\max\{2,H^{-1}\log(1/\delta)\}$.
Markov gives $N_p(u)\geq t\delta^{1/p}\geq te^{-H}$; hence
\begin{equation}\label{eq:directional-erasure}
 \PP(|\langle u,X\rangle|>t)
 \leq e^{2H}\PP(|\langle u,R\rangle|>t/(2e^H)),\qquad t\geq0.
\end{equation}

For a symmetric convex body $C$, choose a determinant-maximizing basis
$v_1,\ldots,v_n$ of its polar. The same basis argument shows that
$|\langle v_j,x\rangle|\leq1/n$ for all $j$ implies $x\in C$.
Since $v_j\in C^\circ$, a union bound and
\eqref{eq:directional-erasure} give
\[
 \PP(X\notin C)\leq ne^{2H}\PP(2ne^H R\notin C).
\]
Apply this to the sublevel sets of a finite even convex function $f$
with $f(0)=0$, intersecting with expanding balls if needed.
Integration gives $\E f(X)\leq ne^{2H}\E f(2ne^H R)$.
The inequality $Af(x)\leq f(Ax)$ for $A\geq1$ absorbs the prefactor,
yielding $X\preceq_{\rm cx}BR$ with $B=2n^2e^{3H}$.
Indeed, symmetry reduces every convex test to
$[f(x)+f(-x)]/2-f(0)$. This proves sufficiency.

For the covariance identity, project onto an arbitrary direction and
write $a=\E Z^2$, $b=\E W^2$, and $m=\E U^2$.
The regressions and independences give
\[
 \E ZW=0,\quad \E_LUZ=3a,\quad \E_LUW=-3a,\quad
 \E_RUZ=0,\quad \E_RUW=3(a+b)/2.
\]
The two residual squares in \eqref{eq:defect} have expectations
$m-15a+b$ and $m-6a-2b$. Their indicated weighted sum is $m-12a$,
proving the matrix identity in every direction.
For Gaussian marginals and a feasible covariance inequality, take
independent centered Gaussians $W,N$, independent of $Y$, with covariances
$3r^2\Sigma_\nu$ and $\Sigma_\mu-12r^2\Sigma_\nu$.
Set
\[
 V=Z+W,\qquad U_L=3Z-W+N,\qquad U_R=2W+N.
\]
Their covariances, independences, and mixture mean verify the bridge.

At covariance equality with $r>0$, \eqref{eq:defect} forces
$U_L=3Z-W$ and $U_R=2W$. Therefore $Z\perp W$ and
$3Z-W\perp Z+W$. For any scalar projection, let $\phi,\psi$ be the
characteristic functions of $Z,W$. Independence gives
\[
 \phi(s+3t)\psi(s-t)=\phi(s)\psi(s)\phi(3t)\psi(-t).
\]
They are twice continuously differentiable and nonzero near zero.
For their local logarithms $F,G$, mixed differentiation yields
$3F''(s+3t)=G''(s-t)$. The two arguments vary independently, so both
second derivatives are constant. Centering gives
$\phi(t)=e^{-at^2/2}$ and $\psi(t)=e^{-3at^2/2}$ locally.
Setting $s=t$ and $s=-3t$, respectively, gives
\[
 \phi(4t)=\phi(t)\phi(3t)\psi(t)\psi(-t),\qquad
 \psi(-4t)=\phi(-3t)\psi(-3t)\phi(3t)\psi(-t).
\]
These formulas enlarge the interval of validity by $4/3$; iteration
proves Gaussianity on the whole line. Every projection is Gaussian,
so both original marginal laws are Gaussian.
Finally, a positive self-rate gives finite variance by
Lemma~\ref{lem:doubling}. Applying \eqref{eq:defect} at the attained
self-rate proves the bound and its equality characterization.
\end{proof}

\subsection{Explicit constants for independent coordinates}
Let $G$ have independent centered coordinates and let $G'$ be an
independent copy. The vector $D_0=G-G'$ is invariant under coordinate
sign changes. For either independent coordinate signs or one common
sign, Jensen and midpoint convexity give
\[
 \varepsilon\odot G\preceq_{\rm cx}D_0
                   \preceq_{\rm cx}2\varepsilon\odot G.
\]
Thus the two sign symmetrizations dominate one another after dilation
by $2$. If the coordinates are $K$-regular, the independently
symmetrized coordinates have the same absolute moments and admit
self-rates $(48K^4)^{-1}$ by Lemma~\ref{lem:scalar}.
Taking products of the coordinate bridges gives this rate for their vector law. Transferring
source and target to the common-sign law loses a factor at most $4$,
giving rate $(192K^4)^{-1}$. Linear images preserve these rates.

Consequently, for $X_i=P_iG_i$ with independent centered
$K_i$-regular coordinates, Corollary~\ref{cor:scores} gives
\begin{equation}\label{eq:original}
 \frac{D}{\prod_{i=1}^d C_i}\preceq_{\rm icx}
       \sum_{J\subseteq[d]}2^{d-|J|}Q_J,
 \qquad
 C_i=\begin{cases}
 16K_i^4,&\text{for symmetric coordinates},\\
 64K_i^4,&\text{otherwise}.
 \end{cases}
\end{equation}
Here $Q_\varnothing=\E D$, and each nonempty score has law
$\langle\zeta_J,X_J^\otimes\rangle$ for a symmetric direction
$\zeta_J\in C_J$ independent of $X_J$. The scores are jointly coupled
as in Corollary~\ref{cor:scores}. For Gaussian slots one may take
$C_i=\sqrt{12}/3$ by Theorem~\ref{thm:self}.
Since $r_i=(3C_i)^{-1}$, Corollary~\ref{cor:comparison-law} also gives
\begin{equation}\label{eq:coordinate-law}
 L\preceq_{\rm icx}D\preceq_{\rm icx}
 3^d\Bigl(\prod_{i=1}^dC_i\Bigr)L.
\end{equation}

\section{Applications}\label{sec:applications}
For a linear map $A:\bigotimes_iH_i\to F$ into a real Banach space,
write $A(X)=A(X^\otimes)$ and use the seminorm $N(u)=\|A(u)\|$.
For finite families $\mathcal D_{J,p}$ of bounded symmetric sets, put
\[
 \mathcal T_p=\E\|A(X)\|+
 \sum_{\varnothing\ne J\subseteq[d]}
 \sum_{D\in\mathcal D_{J,p}}\sup_{u\in D}F_J(u).
\]
Write $h_D$ for the support function of $D$.
\begin{corollary}[Partition transfer]\label{cor:partitions}
Fix $p\geq1$. For slots admitting self-bridges, or whose common-sign symmetrizations
admit them, suppose that, uniformly in $z$,
\[
 \|\langle z,X_J^\otimes\rangle\|_p
 \asymp\sum_{D\in\mathcal D_{J,p}}h_D(z),\qquad J\ne\varnothing.
\]
Then $\|A(X)\|_p\asymp\mathcal T_p$, with constants depending only on
the rates, the scalar comparison constants, and the family sizes.

For $X_i=P_iG_i$ with independent centered coordinates $G_k^i$, explicit
families apply at every order in each of the following cases:
\begin{itemize}
\item[(G)] the coordinates are standard Gaussian;
\item[(L)] $N_k^i(t)=-\log\PP(|G_k^i|\geq t)$ is convex and
  $\inf\{t\geq0:N_k^i(t)\geq1\}=1$;
\item[(R)] the coordinates are $K$-regular and $\|G_k^i\|_2=1/e$.
\end{itemize}
In (G) put $g_k^i(t)=t^2$. In (L) and (R), with $N_k^i$ defined
as above, put
\[
 g_k^i(t)=\begin{cases}
 t^2,&0\leq t\leq1,\\
 N_k^i(t),&t>1.
 \end{cases}
\]
For every partition $\pi$ of $J$ and distinguished index $i_B\in B$
in each block, take
\begin{equation}\label{eq:block-body}
 D=\left\{\bigotimes_{B\in\pi}u_B:
       \sum_k g_k^{i_B}(\|(u_B)_{k,\cdot}\|_2)\leq p
       \quad(B\in\pi)\right\}.
\end{equation}
Rows fix slot $i_B$. Use all distinguished choices in (L) and (R),
and one choice in (G), where they are redundant. Map the sets by
$\bigotimes_{i\in J}P_i$. Then $\|A(X)\|_p\asymp\mathcal T_p$
for every $p\geq1$, with constants depending only on $d$ in (G) and (L),
and on $d,K$ in (R). Scales of nonzero generating coordinates can be
absorbed into the maps $P_i$; zero coordinates may be omitted.
\end{corollary}
\begin{proof}
Take $\sup_{z\in C_J}$ in the scalar estimate. A sum over a finite
family is comparable to its largest term, and
$\sup_{z\in C_J}h_D(z)=\sup_{u\in D}F_J(u)$.
The conclusion follows from \eqref{eq:main-lp}.
Gaussian slots have a universal self-rate by Theorem~\ref{thm:self}.
For convex $N$, right limits at atoms give
$|G|\preceq_{\rm st}2\min(|G|,|G'|)$, where $G'$ is independent.
Since $\min(|G|,|G'|)^{2p}\leq|GG'|^p$, the coordinates are
$2$-regular, so \eqref{eq:original} applies.

For $p\geq2$, use the scalar Gaussian formula
\cite[Theorem~1]{Latala06} and the two scalar tail formulas
\cite[Theorems~1.1 and~1.2]{MellerAllOrders}.
The latter regular-moment theorem assumes doubling for $p\geq1$.
Our convention implies this with constant $K^3$: interpolation gives
$\|G\|_2\leq K^2\|G\|_1$, and hence
$\|G\|_{2p}\leq\|G\|_4\leq K^3\|G\|_p$ for $1\leq p<2$.
In orders one and two, the corresponding inputs are also given in
\cite[Theorems~A.1 and~A.9, arXiv~v4]{MellerB} for (L) and
\cite[Theorems~4.1 and~2.1, arXiv~v2]{MellerR} for (R).
Rowwise Euclidean duality identifies the scalar partition sets with
\eqref{eq:block-body}. The sign comparisons above preserve the gauges
and change the scalar moments by at most $2^{|J|}$, leaving the original
laws in the free slots defining $F_J$.
Rectangular arrays follow by zero padding, since projection to the
original indices decreases every row length.

For $1\leq p\leq2$, each block body at $p=1$ contains the Hilbert
unit ball, while the body at $p=2$ lies in the ball of radius $2$.
In (L) use $N(t)\geq t$ for $t>1$. In (R), Markov gives
$N(t)\geq2+2\log t>2$ for $t>1$, so every admissible row at budget $2$
has length at most $1$. Thus
$\mathcal T_1\leq\mathcal T_p\leq\mathcal T_2\leq2^d\mathcal T_1$.
The estimate at $p=2$ and Lemma~\ref{lem:doubling} extend the result
to this remaining interval.
\end{proof}

In (G), the block balls in \eqref{eq:block-body} contribute
$p^{|\pi|/2}$. The resulting expression is exactly
\cite[(6), (8)]{ALM}. Thus Corollary~\ref{cor:partitions} proves
\cite[Conjecture~2.2]{ALM}; the lower bound was already obtained in
\cite[Theorem~2.1]{ALM}. In (L) at $d=2$, absorb $P_1,P_2$ into $A$
and write $X=G_1$, $Y=G_2$. The mean, the two singleton contractions,
and the three full-split contractions are precisely the
six terms of \cite[Proposition~2.1, (8), arXiv~v4]{MellerB}.
Indeed, rowwise duality and
$\sup_{u\in D}\|A(u)\|=\sup_{\ell\in B_{F^*}}h_D(A^*\ell)$
identify the terms. Hence
$\|A(X,Y)\|_p\asymp W^{X,Y}(p)$, with $W^{X,Y}$ as defined there,
in every real Banach space, supplying the matching upper bound.
The same six contractions give the quadratic formula in (R), with its
regular-moment gauges and constants depending only on $K$.

\subsection{Tail consequence}
The case $D=0$ almost surely is immediate; assume otherwise.
For $T\geq0$, put
$q_p(T)=\inf\{t\geq0:\PP(T>t)\leq e^{-p}\}$.
Write
\[
 \mathcal Q_p=\sum_{J\subseteq[d]}b_J\sup_{z\in C_J}
 q_p(|\langle z,X_J^\otimes\rangle|),
\]
where the empty test is $\E D$.
Let $M=2^d/r_*$ and $p_0=1+2\log M+\log4$.
Lemma~\ref{lem:doubling} applies to $D$ and the absolute linear tests
with constant at most $M$. For $p\geq p_0$, Markov gives
$q_p(T)\leq e\|T\|_p$.
For nonzero $T$, Paley--Zygmund at $u=p/p_0\geq1$ gives
\[
 \PP(T>\|T\|_u/2)\geq M^{-2u}/4>e^{-p}.
\]
Iterated doubling therefore yields
\[
 \frac{\|T\|_p}{2M^{\lceil\log_2 p_0\rceil}}
 \leq q_p(T)\leq e\|T\|_p.
\]
Thus \eqref{eq:main-lp} gives $q_p(D)\asymp\mathcal Q_p$ for $p\geq p_0$.
The comparison law satisfies $L\geq b_\varnothing\E D$ and
\[
 \|L\|_{2p}\leq\|D\|_{2p}\leq M\|D\|_p
 \leq(M/r_*)\|L\|_p,\qquad p\geq1.
\]
Put $p_1=1+2\log(M/r_*)+\log4\leq2p_0$.
For $p\geq p_1$, the same argument and \eqref{eq:comparison-law} give
$q_p(L)\asymp\|L\|_p\asymp\|D\|_p$.
For $0<p<p_1$, each of $q_p(L)$, $\mathcal Q_p$, and
$q_p(D\vee\E D)$ lies between positive rate-dependent multiples of
$\E D$: the empty split gives the lower bounds, and monotonicity,
Markov, and $\|D\|_{p_1}\leq M^{\lceil\log_2p_1\rceil}\E D$
give the upper bounds. Since $q_p(D)\gtrsim\E D$ already holds for
$p\geq p_0$, this proves
\begin{equation}\label{eq:quantiles}
 \begin{aligned}
 q_p(D)&\asymp\mathcal Q_p\asymp q_p(L),&&p\geq p_0,\\
 q_p(D\vee\E D)&\asymp\mathcal Q_p\asymp q_p(L),&&p>0.
 \end{aligned}
\end{equation}
The comparison constants depend only on $d$ and the rates.
For regular coordinates, the explicit rates give
$p_0\lesssim1+d+\sum_i\log K_i$.
For $p\geq p_0$, the common scale is also comparable to
$\sum_Jb_JW_{p,J}$ and, in cases (G), (L), and (R), to $\mathcal T_p$.

The order of the threshold cannot be reduced uniformly. In slot $i$,
if $K_i^{-4}\leq1/2$, use a signed Bernoulli coordinate with nonzero
mass $K_i^{-4}$; otherwise use the sum of two independent sign
coordinates. The generating coordinates are $K_i$-regular. For the
absolute product $D$ of these linear forms,
\[
 \PP(D>0)=\prod_i\min(K_i^{-4},1/2).
\]
Hence $q_p(D)=0$ for
$p\leq\sum_i\max(4\log K_i,\log2)$, whereas the empty split in
\eqref{eq:quantiles} is positive.

\par\smallskip
\noindent\textit{AI disclosure.}
The author completed this paper with the assistance of OpenAI's GPT models.
The author takes full responsibility for the correctness of the paper.

\end{document}